%% file: Horocycle_fluctuations.tex
\documentclass[11pt,reqno]{amsart}
\usepackage[T1]{fontenc}
\usepackage{amsmath,amssymb,amsthm,mathtools}
\usepackage[margin=1.1in]{geometry}
\usepackage{graphicx}
\usepackage{tikz}
\usepackage[hidelinks]{hyperref}
\newtheorem{theorem}{Theorem}[section]
\newtheorem{lemma}[theorem]{Lemma}
\newtheorem{corollary}[theorem]{Corollary}
\newtheorem{conjecture}[theorem]{Conjecture}
\theoremstyle{remark}

\newcommand{\R}{\mathbb R}
\newcommand{\Z}{\mathbb Z}
\title{A mean-square lower bound for the Ford-circle density}
\author{Alberto Verjovsky}
\date{}
\begin{document}
\begin{abstract}
This note is motivated by the author's earlier work on boxes in the unit tangent bundle of the modular orbifold, where the exponent $1/2$ was shown to be optimal for indicator functions whose boundary is transverse to the closed horocycles. Here we treat the cusp region, whose boundary is tangent to them. Let $L(y)$ be the length of the part of a horizontal unit segment at height $y$ contained in the Ford disks. We prove that the mean square of $L(x^{-2})-3/\pi$ on $[X,2X]$ is at least a constant times $X^{-3}\log X$ on every sufficiently large dyadic interval. The same lower bound holds for the mean over integer values of $x$. The proof uses no information about the zeros of the Riemann zeta function. The lower bound comes from the square-root shape of the chords cut out by the Ford disks, read at the rational frequencies $1/q$. Each odd squarefree $q\le X^{1/4}$ contributes at least a constant times $1/q$ after normalization. We also treat a compactly supported signed cusp observable of mean zero. For both functions we compute the contribution of the individual tangencies to the mean square of a second difference. Under the Riemann hypothesis, for which a machine-checked proof in Lean was announced in November 2026, the lower bound shows that the exponent $3/2$ in Kontorovich's conditional estimate $L(x^{-2})-3/\pi\ll_\varepsilon x^{-3/2+\varepsilon}$ is optimal, and that the $\varepsilon$-loss cannot be removed.
\end{abstract}
\maketitle

\section{Introduction and results}

This work is motivated by the author's earlier paper \cite{Verjovsky93} on the arithmetic, geometry and dynamics of the unit tangent bundle $M=\mathrm{PSL}_2(\R)/\mathrm{PSL}_2(\Z)$ of the modular orbifold. Let $m_y$ be the probability measure on the closed orbit of period $1/y$ of the horocycle flow, and let $m$ be the normalized Haar measure. Zagier \cite{Zagier} showed that $m_y(f)=m(f)+O_\varepsilon(y^{3/4-\varepsilon})$ for every smooth compactly supported $f$ if and only if the Riemann hypothesis holds. In \cite{Verjovsky93} the author studied indicator functions of \emph{boxes}: sets swept out by segments of unstable horocycles of equal length, over a base lying in a leaf of the stable foliation of the geodesic flow. The map $\Psi(u,v)=u/v+iv^{-2}$ carries the lattice points with coprime coordinates to the points of tangency of the Ford circles. With it, the number of times a closed horocycle crosses the base of a box becomes a count of primitive lattice points in a dilated trapezium. Mertens' theorem then gives $m_y(\chi_C)=m(\chi_C)+O(y^{1/2}|\log y|)$, and it was shown there that the exponent $1/2$ cannot be improved. The point made in \cite{Verjovsky93} is that the Riemann hypothesis is also a question of regularity. An indicator function whose boundary is transverse to the closed horocycles loses a quarter in the exponent predicted for smooth functions.

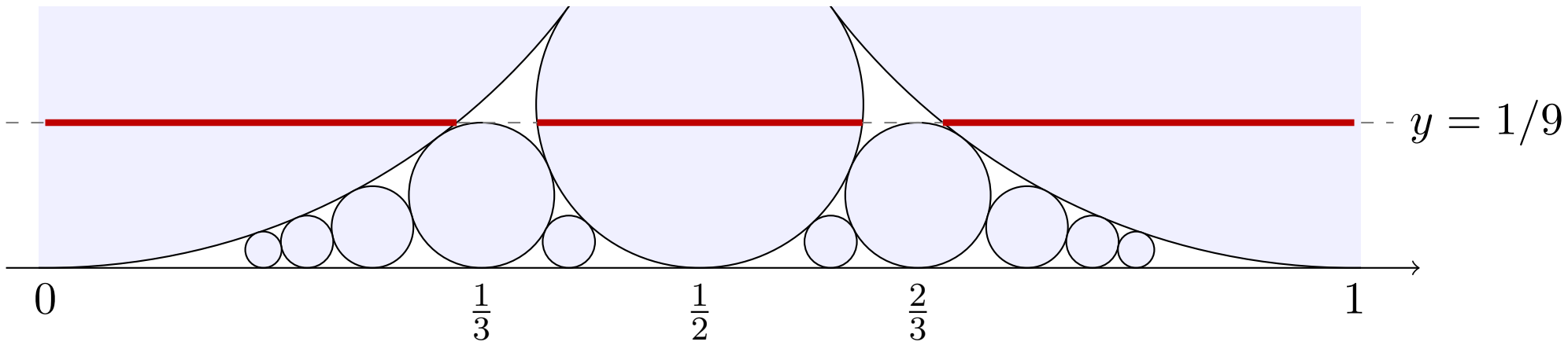
\begin{figure}[ht]
\centering
\begin{tikzpicture}[x=11cm,y=11cm,line width=0.4pt]
\begin{scope}
\clip (-0.005,-0.01) rectangle (1.005,0.2);
\input{ford_disks.tikz}
\end{scope}
\draw[->] (-0.03,0)--(1.05,0);
\draw[dashed,gray] (-0.03,1/9)--(1.03,1/9) node[right,black] {$y=1/9$};
\input{ford_chords.tikz}
\foreach \x/\l in {0/0,1/1,0.5/\tfrac12,0.33333/\tfrac13,0.66667/\tfrac23}
  \draw (\x,0) node[below] {$\l$};
\end{tikzpicture}
\caption{Ford disks over $[0,1]$ with denominators $c\le6$, cut off at height $0.2$, and the horizontal line at height $y=1/9$. The thick segments are the chords whose total length is $L(1/9)$. The disks of denominator $3$ are tangent to the line from below. In the variable $x=y^{-1/2}$, the chord of a disk of denominator $c$ is born at $x=c$ with a square-root singularity.}
\label{fig:ford}
\end{figure}

The present paper studies the intermediate case of the cusp region $\{\operatorname{Im}z>1\}$. Its boundary lifts to the Ford circles. These are themselves horocycles, and they are tangent to the closed horocycle at height $y=1/c^2$, not transverse to it. A tangency produces chords with square-root endpoints instead of jumps (Figure~\ref{fig:ford}). We show that this is enough to attain the exponent $3/4$, the one predicted for smooth functions: in mean square the error is at least of order $y^{3/4}(\log 1/y)^{1/2}$.

For relatively prime integers $a,c$, with $c\ge1$, the Ford disk at $a/c$ is the open Euclidean disk in the upper half-plane tangent to the real axis at $a/c$ and of radius $1/(2c^2)$. Let $L(y)$ denote the Lebesgue measure of the set of $t\in[0,1]$ for which $t+iy$ belongs to a Ford disk. Here and below disks based at translates of a rational are included. Since the hyperbolic line element at height $y$ is $dt/y$, this is also a proportion of hyperbolic length.

On the modular surface $\mathrm{PSL}_2(\Z)\backslash\mathbb H$, the disks are the translates of the cusp above height one, apart from the horoball at infinity. Thus $L(y)$ is the fraction of the closed horocycle at height $y$ that lies in this cusp region. The relation to the equidistribution of closed horocycles is discussed by Athreya, Cobeli and Zaharescu \cite[\S2]{ACZ}. They prove that $L(y)\to 3/\pi$ and give an elementary error estimate.

\begin{theorem}\label{th:ford}
Let $D(x)=L(x^{-2})-3/\pi$. There are absolute constants $c_0>0$ and $X_0>1$ such that
\[
 \frac1X\int_X^{2X}|D(x)|^2\,dx\ge c_0\frac{\log X}{X^3}
 \qquad(X\ge X_0).
\]
For every sufficiently large integer $N$ one also has
\[
 \frac1N\sum_{N\le n\le2N}|D(n)|^2\gg \frac{\log N}{N^3},
 \qquad
 \max_{N\le n\le2N}|D(n)|\gg N^{-3/2}\sqrt{\log N}.
\]
\end{theorem}

\begin{figure}[ht]
\centering
\includegraphics[width=0.9\textwidth]{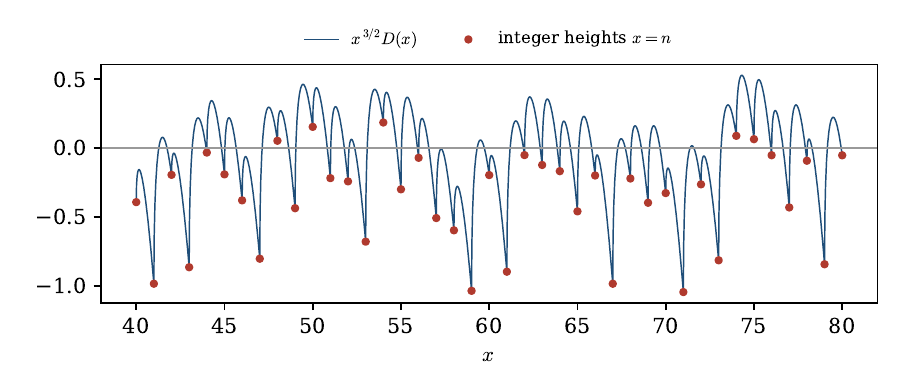}
\caption{The normalized error $x^{3/2}D(x)$ for $40\le x\le80$, computed from the chord formula \eqref{eq:general} with exact values of $\phi$. The dots are the integer heights. A new chord is born at each integer $m$, with a square-root singularity of weight $2\phi(m)/m$. The integer heights fall at these singularities, where the error has a cusp.}
\label{fig:fluct}
\end{figure}

The result is unconditional. It rules out a uniform $O(y^{3/4})$ error, even on average and even at the heights $y=n^{-2}$. A loss of $y^{-\varepsilon}$ in the exponent is compatible with the lower bound. The integer heights are distinguished geometrically: at $y=n^{-2}$ the line touches the tops of the disks of denominator $n$. Figure~\ref{fig:fluct} shows the normalized error $x^{3/2}D(x)$.

\subsection*{A compactly supported observable}
For $v\ge1$ let $C_v(y)$ be the fraction of the closed horocycle at height $y$ in the cusp above height $v$ in the standard fundamental domain. We also consider
\begin{equation}\label{eq:G}
 G(x)=\bigl(C_2-7C_8+14C_{32}-8C_{128}\bigr)(1/(2x^2)).
\end{equation}
The coefficients sum to zero, so the corresponding function on the surface is compactly supported. It depends only on the height in the cusp, so it is an incomplete Eisenstein series, and it is orthogonal to all cusp forms. Its hyperbolic mean vanishes because the area above height $v$ is $1/v$ and $1/2-7/8+14/32-8/128=0$. We show in Section~\ref{sec:chords} that $C_v(y)=v^{-1}L(vy)$. Since the constants cancel, $G$ is a fixed combination of dilates of $D$:
\begin{equation}\label{eq:Gdil}
 G(x)=\tfrac12D(x)-\tfrac78D(x/2)+\tfrac7{16}D(x/4)-\tfrac1{16}D(x/8).
\end{equation}

\begin{theorem}\label{th:signed}
All three conclusions of Theorem~\ref{th:ford} hold with $G$ in place of $D$.
\end{theorem}

Theorem~\ref{th:signed} does not follow from Theorem~\ref{th:ford}, because the four terms in \eqref{eq:Gdil} could cancel. Its interest is that $G$ comes from a compactly supported function of mean zero on the surface. Its fluctuations therefore cannot be attributed to the mass of the cusp. The heights in \eqref{eq:G} were chosen so that the chord sums are dilates by powers of two. Their coefficients are those of
\[
 (1-z)(1-2z)(1-z/2)=1-\tfrac72z+\tfrac72z^2-z^3.
\]
The roots at $2$ and $1/2$ give compact support and zero hyperbolic mean, respectively, after the chord lengths are rescaled. The root at $1$ makes the sum of the four rescaled chord coefficients vanish.

\subsection*{Relation to earlier work}
The rate of equidistribution of closed horocycles on finite-area surfaces has been studied by spectral methods since Zagier \cite{Zagier} and Sarnak \cite{Sarnak}. Uniform versions for pieces of closed horocycles are due to Hejhal \cite{Hejhal} and Str\"ombergsson \cite{Strombergsson}. On compact surfaces Flaminio and Forni \cite{FF} obtained asymptotic expansions of horocycle ergodic averages in terms of invariant distributions. Deviations of ergodic averages in the noncompact case were studied by Str\"ombergsson \cite{Strombergsson2}. For the Ford disks, Kontorovich \cite{Kontorovich} wrote $L(y)-3/\pi$ as a contour integral involving the scattering coefficient $\zeta(2s-1)/\zeta(2s)$; see also \cite[\S2.3]{ACZ}. The author's paper \cite{Verjovsky93} relates the count of crossings of boxes to Farey sequences, and hence to the theorems of Franel \cite{Franel} and Landau \cite{Landau}. Totient-weighted discrete measures and their rates of convergence were studied in \cite{Verjovsky,NV}.

In these spectral approaches the size of the error is controlled by the zeros of $\zeta$. Lower bounds would then come from an oscillation argument applied to the contributions of the zeros. Our method is different. In the variable $x=y^{-1/2}$, the function $D$ is a sum of chord lengths. Each chord is born with a square-root singularity at an integer $m$, with weight $2\phi(m)/m$. We read these singularities at the rational frequencies $1/q$. There the totient weights have a mean of exact order $q^{-2}$ for squarefree $q$, and each square-root singularity contributes a factor of order $q^{3/2}$. The product has squared modulus of order $1/q$, and summing over $q$ produces the factor $\log X$. The argument needs no information about $\zeta$. It gives the logarithmic factor, and it extends to integer heights. We do not know how to obtain the logarithmic factor from the spectral representation.

\subsection*{The Riemann hypothesis}
Following Zagier \cite{Zagier} and Sarnak \cite{Sarnak}, Kontorovich observed \cite{Kontorovich}, \cite[\S2.3]{ACZ} that
\[
 L(y)=\frac3\pi+O_\varepsilon\bigl(y^{3/4-\varepsilon}\bigr)\quad\text{for every }\varepsilon>0
\]
holds if and only if the Riemann hypothesis holds. With $y=x^{-2}$ the bound reads $D(x)\ll_\varepsilon x^{-3/2+\varepsilon}$.

On 20 November 2026 L.~Alpöge announced a proof of the Riemann hypothesis, and of the generalized Riemann hypothesis for Dirichlet $L$-functions, found with Anthropic's model Claude. The proof was released as a formal development in the Lean~4 proof assistant, depending only on Mathlib \cite{Alpoge}. On 21 November 2026 the Lean FRO and the Mathlib Initiative issued a joint statement certifying that the formal statement is Mathlib's statement of the Riemann hypothesis and that the proof checks \cite{LeanFRO}. Independent kernel checks have been reported, for instance in \cite{Sutherland}. A considerably shorter Lean proof of the same theorems was released on 25 November 2026 \cite{Sernau}. The release did not include a conventional written proof. Human-readable expositions are in preparation, see for instance \cite{Rubinstein}.

The results of this paper do not depend on these developments. However, if the Riemann hypothesis is granted, Theorems~\ref{th:ford} and~\ref{th:signed} combine with Kontorovich's equivalence as follows.

\begin{corollary}\label{cor:RH}
Assume the Riemann hypothesis, and let $U=D$ or $U=G$. Then for every $\varepsilon>0$ and all sufficiently large $X$,
\[
 X^{-3/2}\sqrt{\log X}\ \ll\
 \Bigl(\frac1X\int_X^{2X}|U(x)|^2\,dx\Bigr)^{1/2}
 \ \le\ \sup_{X\le x\le2X}|U(x)|\ \ll_\varepsilon\ X^{-3/2+\varepsilon}.
\]
The same holds with the mean over integers $N\le n\le 2N$ in place of the integral. In particular the exponent $3/2$, equivalently $3/4$ in the height variable, is optimal in the root-mean-square sense. No bound $U(x)\ll x^{-3/2}$ can hold, even on average over $[X,2X]$ or over integer $x$.
\end{corollary}

\begin{proof}
The lower bounds are Theorems~\ref{th:ford} and~\ref{th:signed}. For $U=D$ the upper bound is Kontorovich's estimate, and for $U=G$ it follows from \eqref{eq:Gdil}.
\end{proof}

Thus, under the Riemann hypothesis, the size of the fluctuations is determined up to a factor between $\sqrt{\log X}$ and $X^{\varepsilon}$. We expect the lower bound to give the true order; see Conjecture~\ref{conj:asym}.

\subsection*{Second differences}
The lower bounds come from the square-root singularity at the birth of each chord. This can be made visible pointwise. A second difference at a short scale $h$ annihilates the constant and is small on the chords already present. What remains comes from the chords born within distance $h$, and Theorem~\ref{th:second} computes its mean square exactly. The answer depends only on the mean square of the weights. Unlike the main lower bound, it does not involve any cancellation at rational frequencies.

\subsection*{Organization}
Section~\ref{sec:chords} writes $D$ and $G$ as sums of chord lengths. Section~\ref{sec:fourier} estimates their Fourier integrals at rational frequencies. Section~\ref{sec:mean} proves Theorems~\ref{th:ford} and~\ref{th:signed}. Section~\ref{sec:second} treats second differences, and Section~\ref{sec:asym} formulates an expected asymptotic.

\section{Chord lengths}\label{sec:chords}

Set $r(n)=\phi(n)/n$ for positive integers and $r(t)=0$ for all other real $t$. Let $u_+=\max(u,0)$ and write
\[
 J_m(x)=\frac{\sqrt{(x^2-m^2)_+}}{x^2}.
\]
For $0<y<1/v$, a point $t+iy$ belongs to the lifted cusp horoball based at a reduced fraction $a/c$ precisely when
\[
 \frac{y}{c^2((t-a/c)^2+y^2)}>v .
\]
The intervals on this line have disjoint interiors and length
$2\sqrt y\,c^{-1}\sqrt{(v^{-1}-c^2y)_+}$. There are $\phi(c)$ centers modulo one, with the interval at zero counted periodically. Thus, at small heights,
\[
 C_v(y)=2\sqrt y\sum_{c\ge1}r(c)\sqrt{(v^{-1}-c^2y)_+}
       =v^{-1}L(vy).
\]
Since $J_c(x/2^j)=2^jJ_{2^jc}(x)$, the two functions in our theorems have the common form
\begin{equation}\label{eq:general}
 U(x)=\sum_{m\le x}b_mJ_m(x)-b_*,\qquad
 \begin{cases}
 b_m=2r(m),\ b_*=3/\pi & (U=D),\\
 b_m=\displaystyle\sum_{j=0}^3 a_jr(m/2^j),\ b_*=0 &(U=G),
 \end{cases}
\end{equation}
where $(a_0,a_1,a_2,a_3)=(1,-7/2,7/2,-1)$. In both cases the coefficients are bounded.

\section{Fourier coefficients on a finite interval}\label{sec:fourier}

Write $e(t)=\exp(2\pi it)$. Fix $w\ge0$ in $C_c^\infty(1,2)$ with $\int w=1$, and let $V$ be the total variation of $w$. All implied constants below may depend on this fixed function. We use two elementary facts. If $f$ has bounded variation $V(f)$ and compact support, then $|\sum_k f(k)-\int f|\le V(f)$. If $\|\theta\|$ denotes the distance to the nearest integer and $\theta\notin\Z$, then $|\sum_{k\le K}e(k\theta)|\le 1/(2\|\theta\|)$ for every $K$.

\begin{lemma}\label{lem:arith}
For $(a,Q)=1$ and $X\ge2$,
\[
 \frac1X\sum_{n\ge1}r(n)w(n/X)e(-an/Q)
 =c_Q+O\bigl(QX^{-1}\log(2X)\bigr),
 \qquad c_Q=\sum_{Q\mid d}\frac{\mu(d)}{d^2}.
\]
If $Q$ is squarefree then
$c_Q=\mu(Q)/(\zeta(2)\prod_{p\mid Q}(p^2-1))$.
Otherwise $c_Q=0$.
\end{lemma}
\begin{proof}
Insert $r(n)=\sum_{d\mid n}\mu(d)/d$ and write $n=dk$. Since $w(n/X)=0$ for $n>2X$, the left side equals
\[
 \sum_{d\le2X}\frac{\mu(d)}d\,S_d,\qquad
 S_d=\frac1X\sum_{k\ge1}w(dk/X)e(-adk/Q).
\]
If $Q\mid d$, the exponential equals $1$. The function $k\mapsto w(dk/X)$ has total variation $V$ and integral $X/d$. Hence $S_d=1/d+O(1/X)$. These $d$ contribute
\[
 \sum_{\substack{d\le2X\\ Q\mid d}}\frac{\mu(d)}{d^2}+O\Bigl(\frac1X\sum_{d\le2X}\frac1d\Bigr)
 =c_Q+O\Bigl(\frac{\log(2X)}X\Bigr),
\]
since $\sum_{d>2X}d^{-2}=O(1/X)$.

If $Q\nmid d$, then $\theta=ad/Q$ is not an integer, because $(a,Q)=1$. Hence $\|\theta\|\ge1/Q$, and the partial sums of $e(-k\theta)$ are at most $Q/2$ in modulus. Abel summation against $w(dk/X)$ gives $|S_d|\le QV/(2X)$. These $d$ contribute $O(QX^{-1}\log(2X))$.

For the formula for $c_Q$, write $d=Qe$. If $Q$ is not squarefree then $\mu(d)=0$ for all such $d$, and $c_Q=0$. If $Q$ is squarefree then only $e$ coprime to $Q$ contribute, and $\mu(Qe)=\mu(Q)\mu(e)$. Hence
\[
 c_Q=\frac{\mu(Q)}{Q^2}\sum_{(e,Q)=1}\frac{\mu(e)}{e^2}
 =\frac{\mu(Q)}{Q^2\zeta(2)}\prod_{p\mid Q}\Bigl(1-\frac1{p^2}\Bigr)^{-1}
 =\frac{\mu(Q)}{\zeta(2)\prod_{p\mid Q}(p^2-1)}.\qedhere
\]
\end{proof}

For the unsigned density take $\alpha_q=1/q$, and for the signed density take $\alpha_q=1/(8q)$, always with $q$ odd and squarefree. Applying Lemma~\ref{lem:arith} in \eqref{eq:general} gives
\begin{equation}\label{eq:B}
 \frac1X\sum_m b_m w(m/X)e(-\alpha_q m)
 = B_q+O(qX^{-1}\log(2X)),\quad
 B_q=\begin{cases}2c_q &(D),\\-5c_q/12 &(G).\end{cases}
\end{equation}
For $D$ this is Lemma~\ref{lem:arith} with $Q=q$. For $G$, the term $a_jr(m/2^j)$ is supported on $m=2^jk$, and $e(-2^jk/(8q))=e(-k/(2^{3-j}q))$. Lemma~\ref{lem:arith}, applied with $X/2^j$ in place of $X$ and $Q=2^{3-j}q$, shows that this term contributes $2^{-j}a_jc_{2^{3-j}q}$. Here $c_{8q}=c_{4q}=0$ and $c_{2q}=-c_q/3$, so
\[
 B_q=\tfrac14a_2c_{2q}+\tfrac18a_3c_q=-\tfrac7{24}c_q-\tfrac18c_q=-\tfrac5{12}c_q .
\]
In particular, $|B_q|\gg q^{-2}$ in both cases.

\begin{lemma}\label{lem:end}
Set $H(x)=x^{3/2}U(x)$ and
\[
 T_X(\alpha)=X^{-1}\int w(x/X)H(x)e(-\alpha x)\,dx.
\]
For $\alpha>0$ and $\alpha X\ge1$, one has
\[
 T_X(\alpha)=\kappa\alpha^{-3/2}\frac1X
 \sum_m b_mw(m/X)e(-\alpha m)+O(X^{-1}\alpha^{-5/2}),
 \quad
 \kappa=\frac{\sqrt2\,\Gamma(3/2)e^{-3\pi i/4}}{(2\pi)^{3/2}} .
\]
\end{lemma}
\begin{proof}
Only chords with $m<2X$ meet the support of $w(x/X)$. Fix such an $m$, and write $x=m+Xv$, $t=m/X\in(0,2)$ and $s=\alpha X\ge1$. Since
\[
 x^{3/2}J_m(x)=\sqrt{x-m}\,\sqrt{\frac{x+m}{x}}
 =X^{1/2}v^{1/2}\sqrt{1+\frac t{t+v}},
\]
the contribution of this chord to $T_X(\alpha)$ is
\[
 X^{1/2}e(-\alpha m)\,I_t(s),\qquad
 I_t(s)=\int_0^\infty v^{1/2}A_t(v)e(-sv)\,dv,
 \quad A_t(v)=w(t+v)\sqrt{1+\frac t{t+v}}.
\]
On the support of $w(t+v)$ one has $t+v\ge1$, so $A_t$ is smooth on $[0,\infty)$ and supported in $[0,2]$. Its derivatives of each fixed order are bounded uniformly in $t\in(0,2)$, and $A_t(0)=\sqrt2\,w(t)$.

Put $g_t(v)=A_t(v)-A_t(0)e^{-v}$ and $F_t(v)=v^{1/2}g_t(v)$. Since $g_t(0)=0$, we can write $g_t(v)=v\,h_t(v)$ with $h_t$ smooth and with derivatives bounded uniformly in $t$. Hence $F_t^{(j)}(v)\ll v^{3/2-j}$ for $0<v\le1$ and $j\le3$. For $v\ge1$, $F_t^{(j)}(v)\ll e^{-v/2}+\mathbf 1_{v\le2}$. We split $\int_0^\infty F_t(v)e(-sv)\,dv$ at $v=1/s$. The integral over $[0,1/s]$ is at most $\int_0^{1/s}v^{3/2}dv\ll s^{-5/2}$. On $[1/s,\infty)$ we integrate by parts three times. Each step gains a factor $(2\pi s)^{-1}$. The boundary terms at $v=1/s$ are $O(s^{-j-1}|F_t^{(j)}(1/s)|)=O(s^{-5/2})$ for $j=0,1,2$, and there are none at infinity. The final integral is at most
\[
 s^{-3}\int_{1/s}^\infty|F_t'''(v)|\,dv\ll s^{-3}\Bigl(\int_{1/s}^1v^{-3/2}dv+1\Bigr)\ll s^{-5/2}.
\]
All bounds are uniform in $t$. It remains to evaluate
\[
 A_t(0)\int_0^\infty v^{1/2}e^{-v}e(-sv)\,dv=A_t(0)\Gamma(3/2)(1+2\pi is)^{-3/2}.
\]
With the principal branch, $(1+2\pi is)^{-3/2}=(2\pi s)^{-3/2}e^{-3\pi i/4}+O(s^{-5/2})$. Therefore
\[
 I_t(s)=\sqrt2\,w(t)\Gamma(3/2)(2\pi s)^{-3/2}e^{-3\pi i/4}+O(s^{-5/2}).
\]
Multiplying by $X^{1/2}b_me(-\alpha m)$ and using $X^{1/2}s^{-3/2}=\alpha^{-3/2}X^{-1}$, the main terms give the asserted main term. The error per chord is $O(X^{1/2}s^{-5/2})=O(\alpha^{-5/2}X^{-2})$. There are $O(X)$ chords and the $b_m$ are bounded, so the total error is $O(X^{-1}\alpha^{-5/2})$.

Finally, the constant $-b_*$ contributes $-b_*X^{3/2}\int w(u)u^{3/2}e(-\alpha Xu)\,du$. Three integrations by parts bound this by $O(X^{3/2}(\alpha X)^{-3})$. This is $O(X^{-1}\alpha^{-5/2})$ because $\alpha X\ge1$.
\end{proof}

\section{Mean square and integer samples}\label{sec:mean}

We use the Hilbert space $\mathcal H=L^2(w(x/X)\,dx/X)$, with inner product $\langle f,g\rangle$. Then $T_X(\alpha)=\langle H,e_\alpha\rangle$, where $e_\alpha(x)=e(\alpha x)$.

\begin{lemma}\label{lem:bessel}
Let $\alpha_1,\dots,\alpha_R$ be real numbers, and let $\Gamma=(\langle e_{\alpha_j},e_{\alpha_k}\rangle)_{j,k}$ be their Gram matrix. If every row of $\Gamma$ has absolute sum at most $\Lambda$, then
\[
 \sum_{j=1}^R|\langle f,e_{\alpha_j}\rangle|^2\le\Lambda\,\|f\|^2\qquad(f\in\mathcal H).
\]
\end{lemma}
\begin{proof}
Put $\beta_j=\langle f,e_{\alpha_j}\rangle$. By Cauchy--Schwarz,
\[
 \sum_j|\beta_j|^2=\Bigl\langle f,\sum_j\beta_je_{\alpha_j}\Bigr\rangle
 \le\|f\|\,\Bigl\|\sum_j\beta_je_{\alpha_j}\Bigr\|.
\]
The last norm squared equals $\sum_{j,k}\beta_j\overline{\beta_k}\Gamma_{jk}$. The matrix $\Gamma$ is Hermitian, so Schur's test bounds this by $\Lambda\sum_j|\beta_j|^2$. Dividing gives the claim.
\end{proof}

\begin{proof}[Proof of the integral bounds in Theorems~\ref{th:ford} and~\ref{th:signed}]
Let $q$ be odd and squarefree with $q\le Q=\lfloor X^{1/4}\rfloor$. Combining Lemma~\ref{lem:end} with \eqref{eq:B} yields
\[
 T_X(\alpha_q)=\kappa\alpha_q^{-3/2} B_q+
 O(q^{5/2}X^{-1}\log(2X)).
\]
The main term has modulus $\gg q^{3/2}q^{-2}=q^{-1/2}$. The relative error is therefore $O(q^3X^{-1}\log X)=O(X^{-1/4}\log X)$. Hence $|T_X(\alpha_q)|\gg q^{-1/2}$ uniformly in this range, once $X$ is large.

Distinct frequencies satisfy $|\alpha_q-\alpha_{q'}|\ge1/(8qq')\ge1/(8Q^2)$. The Gram matrix entries are $\langle e_{\alpha},e_{\alpha'}\rangle=\overline{\widehat w(X(\alpha-\alpha'))}$, where $\widehat w(t)=\int w(u)e(-tu)\,du$ satisfies $|\widehat w(t)|\ll(1+|t|)^{-2}$. Order the frequencies. The $k$-th neighbour on either side is at distance at least $k/(8Q^2)$. Each absolute row sum is therefore at most
\[
 1+2C\sum_{k\ge1}\Bigl(1+\frac{Xk}{8Q^2}\Bigr)^{-2}\ll1,
\]
since $X/Q^2\ge X^{1/2}$. Lemma~\ref{lem:bessel} gives
\[
 X^{-1}\int w(x/X)|H(x)|^2dx
 \gg \sum_{\substack{q\le Q\\q\ {\rm odd, squarefree}}}|T_X(\alpha_q)|^2
 \gg \sum_{\substack{q\le Q\\q\ {\rm odd, squarefree}}}\frac1q.
\]
The odd squarefree integers have density $\frac12\prod_{p>2}(1-p^{-2})>0$. This follows by summing $\mu^2(n)=\sum_{d^2\mid n}\mu(d)$ over odd integers. Partial summation shows that the last sum is $\gg\log Q\gg\log X$. Finally $w$ is bounded, $w(x/X)=0$ outside $[X,2X]$, and $|H(x)|^2\le(2X)^3|U(x)|^2$ there. Hence
\[
 \frac1X\int_X^{2X}|U(x)|^2dx\gg X^{-3}\log X.\qedhere
\]
\end{proof}

\begin{lemma}\label{lem:interp}
If $U$ has the form \eqref{eq:general} with bounded coefficients and $P_n$ is the affine function interpolating $U(n),U(n+1)$, then
$\sup_{n\le x\le n+1}|U(x)-P_n(x)|\ll n^{-3/2}$.
\end{lemma}
\begin{proof}
The constant $b_*$ is interpolated exactly. For $m<n$ write $J_m(x)=(x-m)^{1/2}(x+m)^{1/2}x^{-2}$. On $[n,n+1]$ the last two factors together have derivatives of orders $j=0,1,2$ bounded by $O(n^{-3/2-j})$. The first factor has $j$-th derivative $O((n-m)^{1/2-j})$. Hence
$|J_m''(x)|\ll n^{-3/2}(n-m)^{-3/2}$. The remainder formula for affine interpolation bounds the error of each such chord by $\frac18\sup|J_m''|$. Summing over $m<n$ gives $O(n^{-3/2})$. The chord born at $n$ and its interpolant are both $O(n^{-3/2})$ throughout the interval. All later chords vanish there.
\end{proof}

\begin{proof}[Proof of the discrete bounds]
By convexity, $\int_n^{n+1}|P_n|^2\le (|U(n)|^2+|U(n+1)|^2)/2$. Hence, by Lemma~\ref{lem:interp},
\[
 \int_N^{2N}|U(x)|^2dx\le2\sum_{N\le n<2N}\int_n^{n+1}\bigl(|P_n|^2+|U-P_n|^2\bigr)
 \le2\sum_{N\le n\le2N}|U(n)|^2+O(N^{-2}).
\]
By the integral bound, the left side is at least $c_0N^{-2}\log N$. For large $N$ the error is at most half of this. This proves the bound for the sum, and the maximum is at least the root mean square.
\end{proof}

\section{Second differences at a tangency}\label{sec:second}

Put $\Delta_h^2U(x)=U(x+h)-2U(x)+U(x-h)$.

\begin{theorem}\label{th:second}
Let $U$ have the form \eqref{eq:general} with bounded coefficients $b_m$, and suppose that $\sum_{n\le X}b_n^2\sim MX$ for some constant $M$. Then
\[
 \lim_{h\downarrow0}\limsup_{X\to\infty}
 \left|\frac{X^2}{h^2}\int_X^{2X}|\Delta_h^2U(x)|^2dx-
 \frac34M\log 2\right|=0.
\]
\end{theorem}

\begin{corollary}\label{cor:second}
Theorem~\ref{th:second} applies to $D$ with $M=M_D=4\prod_{p}(1-2p^{-2}+p^{-3})$, and to $G$ with
\[
 M=M_G=\frac{435}{128}\prod_{p>2}(1-2p^{-2}+p^{-3}).
\]
\end{corollary}

\begin{proof}[Proof of Corollary~\ref{cor:second}]
The function $r(n)^2=\prod_{p\mid n}(1-1/p)^2$ is multiplicative. Write it as $\sum_{d\mid n}g(d)$ with $g$ supported on squarefree $d$ and $g(p)=(1-1/p)^2-1$. Then $\sum_d|g(d)|/d<\infty$, so $r(n)^2$ has a mean value. Its Euler factor is $(1-1/p)+p^{-1}(1-1/p)^2=1-2p^{-2}+p^{-3}$. This gives $M_D$, since $b_n=2r(n)$. The same computation over odd integers shows that the mean of $r(m)^2$ over odd $m$ is $P=\prod_{p>2}(1-2p^{-2}+p^{-3})$.

For $G$, write $n=2^km$ with $m$ odd. Since $r(2^jm)=r(m)/2$ for $j\ge1$, the ratios $b_{2^km}/r(m)$ are $1,-3,9/4,-1/2$ for $k=0,1,2,3$ and vanish for $k\ge4$. The integers with $2$-adic valuation $k$ have density $2^{-k-1}$, and on them the mean of $r(m)^2$ is again $P$. Hence the mean of $b_n^2$ is
\[
 P\Bigl(\frac12+\frac94+\frac{81}{16\cdot8}+\frac1{4\cdot16}\Bigr)=\frac{435}{128}P.\qedhere
\]
\end{proof}

\begin{proof}[Proof of Theorem~\ref{th:second}]
By partial summation the hypothesis gives
\[
 \sum_{X<n\le2X} b_n^2 n^{-3}\sim M\int_X^{2X}\frac{du}{u^3}=\frac{3M}{8X^2}.
\]

Take $0<h<1/8$, and decompose $[X,2X]$ into the cells $|x-n|\le1/2$, together with two partial cells at the ends. On the cell of $n$ write $x=n+u$. The constant is annihilated by $\Delta_h^2$, and the chords with $m>n$ vanish on $x\le n+5/8$.

The chord born at $n$ is $b_nJ_n(n+u)$. We have
\[
 J_n(n+u)=\frac{\sqrt{u_+(2n+u)}}{(n+u)^2}=\sqrt2\,n^{-3/2}\sqrt{u_+}+n^{-5/2}u_+^{3/2}A(u/n),
\]
with $A$ smooth and bounded with its derivatives near zero. The function $u_+^{3/2}A(u/n)$ has a first derivative that is $1/2$-H\"older with bounded constant on $|u|\le5/8$. Hence its second difference is $O(h^{3/2})$, and the remainder contributes $O(n^{-5/2}h^{3/2})$.

For $m<n$ and $|u|\le5/8$ one has $x-m\ge3(n-m)/8$. The bound $|J_m''(x)|\ll n^{-3/2}(n-m)^{-3/2}$ from the proof of Lemma~\ref{lem:interp} therefore remains valid. Since $|\Delta_h^2f(x)|\le h^2\sup_{|z-x|\le h}|f''(z)|$, all earlier chords together contribute $O(n^{-3/2}h^2)$.

Let $k(u)=\sqrt{u_+}$. Then
\[
 \int_{\R}|\Delta_h^2 k(u)|^2du=h^2\log 2.
\]
By scaling, $\Delta_h^2k(u)=h^{1/2}(\Delta_1^2k)(u/h)$, so it suffices to take $h=1$. We first damp $k(u)$ by $e^{-\eta u}$ on $u>0$. The damped function has Fourier transform $\Gamma(3/2)(\eta+it)^{-3/2}$ in the angular frequency $t$. The second difference multiplies the transform by $2\cos t-2$. As $\eta\to0$ the differenced functions converge in $L^2$, by dominated convergence, and $|\Gamma(3/2)|^2=\pi/4$. Plancherel then gives
\[
 \int_{\R}|\Delta_1^2k|^2=\frac1{2\pi}\int_{\R}\frac\pi4\,\frac{(2-2\cos t)^2}{|t|^3}\,dt
 =\frac14\int_0^\infty\frac{6-8\cos t+2\cos(2t)}{t^3}\,dt.
\]
The numerator is $O(t^4)$ at zero. Two integrations by parts reduce the integral to $4\int_0^\infty(\cos t-\cos(2t))\,dt/t=4\log2$. The last identity follows by exponential damping. On the cell we only integrate over $|u|\le1/2$. Since $|\Delta_h^2k(u)|\ll h^2u^{-3/2}$ for $u>1/2$, the omitted part is $O(h^4)$.

Now regard the integral over $[X,2X]$ as a squared norm in the direct sum of the $L^2$ spaces of the cells. The leading term $b_n\sqrt2n^{-3/2}\Delta_h^2k(u)$ has squared norm
\[
 2\bigl(h^2\log 2+O(h^4)\bigr)\sum_{X<n\le2X}b_n^2n^{-3}.
\]
The remaining terms have norm $O(X^{-1}h^2+X^{-2}h^{3/2})$. For each fixed $h$ the two partial cells contribute $O_h(X^{-3})$ to the squared norm. Multiply all norms by $X/h$. The leading norm tends to $(\frac34M\log2+O(h^2))^{1/2}$, and the remaining norms are $O(h)+o_h(1)$. Taking $X\to\infty$ and then $h\downarrow0$, and squaring, gives the stated limit.
\end{proof}

\section{An expected asymptotic}\label{sec:asym}

\begin{figure}[ht]
\centering
\includegraphics[width=0.9\textwidth]{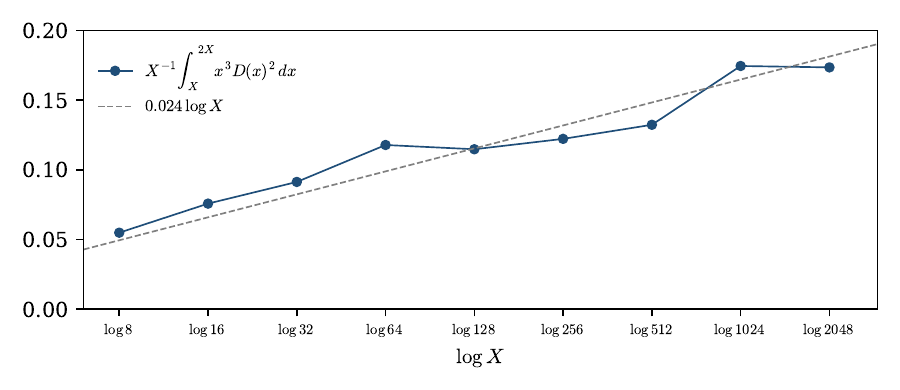}
\caption{The normalized mean square $X^{-1}\int_X^{2X}x^3D(x)^2\,dx$ for $X=2^k$, $3\le k\le11$, together with the least-squares line through the origin. The integrals were computed by the trapezoidal rule with $40$ nodes per unit interval. The values are consistent with growth of order $\log X$. The range is far too short to determine a constant.}
\label{fig:meansq}
\end{figure}

The proof of Theorem~\ref{th:ford} uses only the frequencies $1/q$ with $q\le X^{1/4}$. Lemma~\ref{lem:arith} holds for every reduced fraction $a/q$, with a mean $c_q$ that does not depend on $a$. Lemma~\ref{lem:end} holds for every $\alpha>0$ with $\alpha X\ge1$. At the frequency $\alpha=a/q$ the main term has modulus of order $(q/a)^{3/2}q^{-2}$. Its square is of order $q^{-1}a^{-3}$, which is summable in $a$. Frequencies at spacing of order $1/X$ can be resolved on $[X,2X]$, which suggests that all denominators up to about $X^{1/2}$ contribute. Summing over $q$ then again gives a multiple of $\log X$. This heuristic leads to the following conjecture. Figure~\ref{fig:meansq} shows numerical values on dyadic intervals.

\begin{conjecture}\label{conj:asym}
For $U=D$ and for $U=G$ there is a constant $c_U>0$ such that
\[
 \frac1X\int_X^{2X}|U(x)|^2\,dx\sim c_U\,\frac{\log X}{X^3}\qquad(X\to\infty).
\]
\end{conjecture}

A proof would require two further ingredients. One needs the lemmas uniformly for $q$ up to about $X^{1/2}$, where the error terms above are no longer small. One also needs to show that the off-diagonal interaction between nearby frequencies and the contribution of non-rational frequencies are of lower order. The heuristic suggests that $c_U$ is given by an Euler product built from the $|B_q|^2$. Under the Riemann hypothesis, Conjecture~\ref{conj:asym} would sharpen Corollary~\ref{cor:RH} to an asymptotic for the root mean square.
\subsection*{Funding}
This work was supported by Proyecto PAPIIT, Direcci\'on General de Asuntos del Personal Acad\'emico, Universidad Nacional Aut\'onoma de M\'exico [grant number IN103324].
\subsection*{Acknowledgment}
OpenAI's ChatGPT and Anthropic's Claude assisted in developing the arguments and preparing the manuscript. The author is responsible for the content of the paper.

\medskip
\noindent\textbf{Alberto Verjovsky}\\
Instituto de Matem\'aticas, Unidad Cuernavaca, Universidad Nacional Aut\'onoma de M\'exico.\\
Av. Universidad s/n, Col. Lomas de Chamilpa, C.P. 62210, Cuernavaca, Morelos, M\'exico.\\
\href{mailto:albertoverjovsky@gmail.com}{\nolinkurl{albertoverjovsky@gmail.com}}
\end{document}

%% file: ford_disks.tikz
\draw[fill=blue!6] (0.00000,0.50000) circle (0.50000);
\draw[fill=blue!6] (1.00000,0.50000) circle (0.50000);
\draw[fill=blue!6] (0.50000,0.12500) circle (0.12500);
\draw[fill=blue!6] (0.33333,0.05556) circle (0.05556);
\draw[fill=blue!6] (0.66667,0.05556) circle (0.05556);
\draw[fill=blue!6] (0.25000,0.03125) circle (0.03125);
\draw[fill=blue!6] (0.75000,0.03125) circle (0.03125);
\draw[fill=blue!6] (0.20000,0.02000) circle (0.02000);
\draw[fill=blue!6] (0.40000,0.02000) circle (0.02000);
\draw[fill=blue!6] (0.60000,0.02000) circle (0.02000);
\draw[fill=blue!6] (0.80000,0.02000) circle (0.02000);
\draw[fill=blue!6] (0.16667,0.01389) circle (0.01389);
\draw[fill=blue!6] (0.83333,0.01389) circle (0.01389);

%% file: ford_chords.tikz
\draw[line width=1.6pt,red!75!black] (0.00000,0.11111)--(0.31427,0.11111);
\draw[line width=1.6pt,red!75!black] (0.68573,0.11111)--(1.00000,0.11111);
\draw[line width=1.6pt,red!75!black] (0.37577,0.11111)--(0.62423,0.11111);

%% file: Horocycle_fluctuations.bbl
\begin{thebibliography}{99}
\bibitem{Alpoge} L.~Alpöge, Announcement of a proof of the Riemann hypothesis and of the generalized Riemann hypothesis for Dirichlet $L$-functions, found with Claude, with accompanying Lean~4 development, 20 November 2026. \url{https://alpo.ge/remark.pdf}.
\bibitem{ACZ} J.~S. Athreya, C.~Cobeli and A.~Zaharescu, Radial density in Apollonian packings, \emph{Int. Math. Res. Not. IMRN} 2015, no.~20, 9991--10011.
\bibitem{FF} L.~Flaminio and G.~Forni, Invariant distributions and time averages for horocycle flows, \emph{Duke Math. J.} \textbf{119} (2003), 465--526.
\bibitem{Franel} J.~Franel, Les suites de Farey et le probl\`eme des nombres premiers, \emph{Nachr. Ges. Wiss. G\"ottingen, Math.-Phys. Kl.} (1924), 198--201.
\bibitem{Hejhal} D.~A. Hejhal, On the uniform equidistribution of long closed horocycles, \emph{Asian J. Math.} \textbf{4} (2000), 839--853.
\bibitem{Kontorovich} A.~Kontorovich, Letter to Jayadev Athreya about Ford circles, October 2014 (revised November 2014). \url{https://sites.math.rutgers.edu/~alexk/files/LetterToAthreya.pdf}.
\bibitem{Landau} E.~Landau, Bemerkungen zu der vorstehenden Abhandlung von Herrn Franel, \emph{Nachr. Ges. Wiss. G\"ottingen, Math.-Phys. Kl.} (1924), 202--206.
\bibitem{LeanFRO} Lean FRO and Mathlib Initiative, Lean verification of the Riemann Hypothesis, joint statement, 21 November 2026. \url{https://leanprover-community.github.io/blog/posts/riemann-hypothesis/}.
\bibitem{NV} F.~Nicolae and A.~Verjovsky, Discrete Schwartz distributions and the Riemann zeta-function, \emph{Bull. Braz. Math. Soc. (N.S.)} \textbf{41} (2010), 211--221.
\bibitem{Rubinstein} M.~Rubinstein, An outline of the shortened proof of the Riemann Hypothesis, version~1.5, 27 November 2026; and The Alpöge--Claude proof of the Riemann hypothesis explained for the Riemann zeta function, working draft, 22 November 2026. \url{https://www.math.uwaterloo.ca/~mrubinst/alpoge_claude_grh/}.
\bibitem{Sarnak} P.~Sarnak, Asymptotic behavior of periodic orbits of the horocycle flow and Eisenstein series, \emph{Comm. Pure Appl. Math.} \textbf{34} (1981), 719--739.
\bibitem{Sernau} L.~Sernau et al., \texttt{grh-lean}: a shortened Lean proof of the Riemann hypothesis and the generalized Riemann hypothesis for Dirichlet $L$-functions, 25 November 2026. \url{https://github.com/lsernau/grh-lean}.
\bibitem{Strombergsson} A.~Str\"ombergsson, On the uniform equidistribution of long closed horocycles, \emph{Duke Math. J.} \textbf{123} (2004), 507--547.
\bibitem{Strombergsson2} A.~Str\"ombergsson, On the deviation of ergodic averages for horocycle flows, \emph{J. Mod. Dyn.} \textbf{7} (2013), 291--328.
\bibitem{Sutherland} A.~V. Sutherland, Verification files for the Lean proofs of RH and GRH, 2026. \url{https://math.mit.edu/~drew/grh/}.
\bibitem{Verjovsky} A.~Verjovsky, Discrete measures and the Riemann hypothesis, \emph{Kodai Math. J.} \textbf{17} (1994), 596--608.
\bibitem{Verjovsky93} A.~Verjovsky, Arithmetic geometry and dynamics in the unit tangent bundle of the modular orbifold, in \emph{Dynamical Systems (Santiago, 1990)}, Pitman Res. Notes Math. Ser., vol.~285, Longman Sci. Tech., Harlow, 1993, 263--298.
\bibitem{Zagier} D.~Zagier, Eisenstein series and the Riemann zeta function, in \emph{Automorphic Forms, Representation Theory and Arithmetic}, Tata Inst. Fund. Res. Studies in Math., vol.~10, Tata Institute of Fundamental Research, Bombay, 1981, 275--301.
\end{thebibliography}
